\documentclass[12pt]{amsart}
\usepackage{amsmath}
\usepackage{amsfonts}
\usepackage{amssymb}
\usepackage{amscd}
\usepackage{amsthm}
\usepackage{framed}
\usepackage{fullpage}
\usepackage{graphicx}
\usepackage{latexsym}
\usepackage[numbers]{natbib}  
\usepackage{multirow}
\usepackage{tikz-cd}
\usetikzlibrary{positioning}
\usetikzlibrary{arrows}

\usepackage{xcolor}
\definecolor{Pantone291}{RGB}{155, 203, 235}

\usepackage{hyperref}
\hypersetup{colorlinks,linkcolor={red},citecolor={blue},urlcolor={blue}}

\usepackage{cleveref}
\crefrangeformat{equation}{(#3#1#4--#5#2#6)}
\crefformat{equation}{(#2#1#3)}

\newtheorem{theorem}{Theorem}[section]
\newtheorem{lemma}[theorem]{Lemma}
\newtheorem{proposition}[theorem]{Proposition}
\newtheorem{corollary}[theorem]{Corollary}

\theoremstyle{definition}
\newtheorem{definition}[theorem]{Definition}

\newtheorem{remark}[theorem]{Remark}

\numberwithin{equation}{section}

\newcommand{\CC}{\mathbb{C}}

 \newcommand{\ZZ}{\mathbb{Z}}

\newcommand{\cA}{\mathcal{A}}  
  \newcommand{\cF}{\mathcal{F}}

  \newcommand{\cO}{\mathcal{O}}
  \newcommand{\cR}{\mathcal{R}}

 \newcommand{\bN}{\mathbf{N}}

\newcommand{\fp}{\mathfrak{p}} \newcommand{\fq}{\mathfrak{q}}

\def\dim{\operatorname{dim}}

\newcommand{\ac}{\alpha_C}
\newcommand{\bac}{\bar{\alpha}_C}

\newcommand{\Fun}{\mathcal{F}(\mathbb{Z}\times S^1)}
\newcommand{\KGroup}[2]{%
  \mathcal{K}_{\fq}(#1,#2)%
}
\newcommand{\I}{|1\rangle}

\newcommand{\FA}[2]{ \boldsymbol{A}_{#1 , #2}}
\newcommand{\g}{g_k}

\usepackage{multirow}

\newcommand{\om}{\Omega}

\newcommand{\QuasiMaps}[3][]{%
  \if\relax\detokenize{#1}\relax%
    \operatorname{QuasiMaps}(#2 \mapsto #3)%
  \else%
    \operatorname{QuasiMaps}_{#1}(#2 \mapsto #3)%
  \fi%
}
\title[Positive Traces of Coulomb Branch Algebras]
  {Positive Twisted Traces and Hilbert-Space Completions of $K$-Theoretic Coulomb Branch Algebras}

\author{Keke Zhang}

\email{keke.zhang@uni-hamburg.de}

\date{\today}


\begin{document}
\begin{abstract}
For framed linear quivers of type $A$, we prove that the spherical
twisted trace on the quantized $K$-theoretic Coulomb branch algebra
induces a positive-definite Hermitian pairing when $0<\fq<1$ and the
flavor parameters are generic and unitary. We identify the resulting
Hilbert-space completion with the Weyl-invariant part of a direct sum
of $L^2$-spaces on a compact maximal torus, with one explicit measure
for each cocharacter. The vacuum vector is cyclic in this realization.
\end{abstract}
\maketitle

\label{ktheoretic}

\section{Introduction}\label{sec:introduction}
The $K$-theoretic Coulomb branch algebra organizes BPS line defects
wrapping $S^1$ in a four-dimensional $\mathcal N=2$ theory compactified
on $S^1\times\mathbb R^3$. Their expectation values are holomorphic
functions on the compactified moduli space of vacua in the complex
structure selected by supersymmetry \cite[Section~6.1]{Gaiotto:2010be}.
The torus fibers of this space are locally parametrized by electric
Wilson lines and dual photons \cite{Seiberg:1996nz}. In Schur
quantization, line-defect correlators define a twisted trace, and the
algebra acts from the left and the right on a spherical representation
\cite[Sections~1.1--1.2]{gaiotto2024schur}.

Gaiotto gives a formula for the Schur pairing as a sum of integrals
over a compact torus, indexed by its cocharacter lattice
\cite[Section~3.1, Eq.~(51)]{gaiotto2026kqalgebras}. He observes that a
shift of the integration contour in each summand gives the expected
identity with the twisted trace \cite[Eq.~(52)]{gaiotto2026kqalgebras},
provided the poles of the operator coefficients permit the shift.

For framed linear quivers of type $A$, we establish this identity on
the K theoretic Coulomb branch algebra at $0<\fq<1$ and generic unitary flavor
parameters. Equivariant localization realizes the convolution algebra
of Braverman--Finkelberg--Nakajima \cite{Braverman:2016wma} inside an
algebra of meromorphic difference operators
\cite[Section~2]{schrader2019ktheoretic}. We construct the antilinear
map $\rho$ in this ambient algebra and prove that it restricts to an
automorphism of the K theoretic Coulomb branch algebra itself. The residue and
divisibility conditions on the localization image then justify the
contour shift for every pair of algebra elements. The spherical
twisted trace thus gives a positive-definite Hermitian pairing on
the algebra.

The sectorwise expression for this pairing makes the vacuum map
$a\mapsto a\Omega$ an isometric embedding. To determine its range
after completion, we prove that the vacuum vector is cyclic. For each
Weyl orbit in the cocharacter lattice, we construct algebra elements
whose images under the vacuum map are supported on that orbit and span
a dense subspace of the corresponding summand. It follows that the
completion is the full Weyl-invariant $L^2$-space.

\subsection{Main results}
We write $\fq$ for the standard character of the double cover of the
loop-rotation torus and $\fp=\fq^2$ for the character of the loop coordinate.
Write $T$ for the compact gauge torus (or a maximal compact torus of the
gauge group), $\Lambda$ for its cocharacter lattice, and $\Omega$ for the
spherical vector. Matter weights are the torus weights of the given
representation $N$, and flavor parameters are character values on the
auxiliary flavor torus.

For a framed linear quiver of type $A$, let $G=\prod_i GL(V_i)$, let $W$
be its Weyl group, and put $r=\dim T$. For $b$ in the Coulomb branch
algebra, write $h_0(b;w)$ for the zero-shift coefficient of its
localization. At generic unitary flavor parameters,
\Cref{thm:type-a-trace} gives
\[
 \operatorname{Tr}_G(b)=\frac{(\fp;\fp)_\infty^{2r}}{|W|}
   \int_T h_0(b;w)\mathcal D(w)\,d^\times w,
 \qquad
 \operatorname{Tr}_G(ab)=\operatorname{Tr}_G(g(b)a).
\]
Here $\mathcal D$ includes both root and matter factors. On a term of
shift $\lambda$, the twist $g$ multiplies the coefficient by
$\mathcal D(\fp^\lambda w)/\mathcal D(w)$.

\Cref{thm:type-a-pairing} constructs the antilinear automorphism $\rho$
with $\rho^2=g$ and proves the positive-definite pairing identity
\[
 \operatorname{Tr}_G(\rho(a)b)
 =\frac{(\fp;\fp)_\infty^{2r}}{|W|}
 \sum_{\lambda\in\Lambda}\int_T
 \overline{\Phi_\lambda(a;\zeta)}\,\Phi_\lambda(b;\zeta)\,d^\times\zeta .
\]
Here $\rho$ reverses the shift degree, so only opposite shifts contribute
to the zero-shift coefficient of $\rho(a)b$. The functions $\Phi_\lambda$
incorporate the localized coefficients and a square root of the trace
density.

\Cref{thm:quiver-vacuum-cyclic} identifies the completion of the
regular bimodule in the pairing norm with
\[
 \mathcal H_G=
 \left(\bigoplus_{B\in\Lambda}L^2(T,d\nu_B)\right)^W,
\]
with sector measures and norm as in Definition~\ref{def:quiver-vacuum-space}.
On the dense algebraic orbit $\mathcal A\Omega$, left multiplication
acts by localized difference operators and right multiplication is given
by \eqref{eq:quiver-right-action}. These conclusions also hold for the
pure gauge theory $N=0$.

Section~\ref{sec:background} provides necessary backgrounds such as the convolution construction and equivariant
localization. Section~\ref{sec:algebraic-setup} gives explicit computations of $G =\CC^*$ cases, their operator representation, and the spherical trace. Section~\ref{sec:general-abelian}
constructs the twisted trace for general torus gauge groups and proves
cyclicity of the spherical vector.
Section~\ref{sec:A} proves the trace, positivity, bimodule, and density
results for type A quivers. Section~\ref{sec:examples} gives a
an example.

\section{Background}\label{sec:background}

\subsection{Homological and \texorpdfstring{$K$}{K}-theoretic Coulomb branches}\label{h-k}

Let $G$ be a complex reductive group, $\bN$ a finite-dimensional
$G$-representation, and $G_{\cO}=G(\mathbb C[[z]])$.
Write $\cR_{G,\bN}$ for the Braverman--Finkelberg--Nakajima space of
triples. Its equivariant Borel--Moore homology, equipped with convolution,
gives the quantized homological Coulomb branch algebra
\cite{Braverman:2016wma}:
\[
 \cA_\hbar =
 H_\bullet^{G_{\cO}\rtimes\mathbb C^\times}(\cR_{G,\bN}).
\]
Here $\mathbb C^\times$ rotates the loop variable $z$, and $\hbar$ is
the first Chern class of its standard character in
$H^2_{\mathbb C^\times}(\mathrm{pt})$.

\begin{definition}
The quantized $K$-theoretic Coulomb branch algebra is the convolution algebra
\[
 \KGroup{G}{\bN} =
 K^{G_{\cO}\rtimes\widetilde{\mathbb C^\times}}(\cR_{G,\bN}).
\]
\end{definition}
Here $K$ denotes equivariant coherent $K$-theory, with the convolution
product of \cite[Section~3]{Braverman:2016wma}; see also
\cite[Sections~3 and~7]{teleman2019role}.
We use the double cover $t\mapsto t^2$ of the loop-rotation torus:
its standard character is $\fq$, and the loop coordinate has character
$\fp=\fq^2$. In subsequent $K$-groups we suppress the tilde.

\subsection{The nonabelian algebra and the matter representation}

Keep the complex reductive group $G$ of \Cref{h-k}, and write $G_c$ for
a maximal compact subgroup. In Teleman's notation the full matter
representation is $\bN\oplus\bN^\vee$; the argument $\bN$ of
$\KGroup{G}{\bN}$ denotes the chosen polarization. In his topological
model the pure gauge algebra is the equivariant $K$-homology of
$\Omega G_c$ with its Pontryagin product. Adding matter replaces
$\Omega G_c$ by the space $L_{\bN}$ over the affine Grassmannian.
We retain the scalar flavor circle acting on $\bN$, with character $m$,
in both algebras \cite[Sections~3 and~7]{teleman2019role}.

Teleman describes the effect of matter by a multiplicative Gamma class.
To distinguish the auxiliary base of Jackson's function from our
loop-rotation character $\fp=\fq^2$, denote that base by $r$. For
$0<r<1$ and $h>0$, set $(x;r)_\infty=\prod_{n\geq0}(1-xr^n)$. Then
\[
 \Gamma_r(s;h)=(1-r)^{1-s/h}
   \frac{(r^h;r^h)_\infty}{(r^s;r^h)_\infty},
 \qquad
 \Gamma_r(s+h;h)=\frac{1-r^s}{1-r}\Gamma_r(s;h).
\]
For the multiplicative class, Teleman uses the limiting variables
$Q=r^{-h}$ and $t=r^{-s}$ and the factor
\[
 \Gamma_0(t)=\frac{(Q^{-1};Q^{-1})_\infty}
                    {(t^{-1};Q^{-1})_\infty}
 \qquad (|Q|>1).
\]
Here $Q$ is the loop-shift parameter in Teleman's convention.
For $w$ in a maximal torus $T_{\mathbb C}\subset G$, the class
$\Gamma_{0;\bN}$ is the product of these factors at $t=m w^\chi$
over the weights $\chi$ of $\bN$, counted with multiplicity
\cite[Section~7.6]{teleman2019role}. Its conjugation acts on localized
difference operators through ratios of shifted factors.

\begin{theorem}[{Teleman, \cite[Theorem~5]{teleman2019role}}]\label{teleman5}
Under the embedding $\KGroup{G}{\bN}\hookrightarrow\KGroup{G}{0}$,
the image consists of those operators $D$ for which
$\Gamma_{0;\bN}^{-1}D\,\Gamma_{0;\bN}$ also belongs to $\KGroup{G}{0}$:
\[
 \KGroup{G}{\bN}
 =\bigl\{D\in\KGroup{G}{0}\mid
     \Gamma_{0;\bN}^{-1}D\,\Gamma_{0;\bN}\in\KGroup{G}{0}\bigr\}.
\]
\end{theorem}

\subsection{Equivariant localization and difference operators}

For quiver gauge theories, localization gives a concrete operator model
for this inclusion. Write $\Lambda=X_*(T_{\mathbb C})$ for the
cocharacter lattice, $W$ for the Weyl group, and $\Delta$ for the roots.
Let $\mathcal D_{\mathrm{loc}}$ be the algebra of torus difference
operators with the flavor coefficients understood and with the factors
$1-\fp^k w^\alpha$ inverted for $\alpha\in\Delta$, $k\in\mathbb Z$.
A character $w^\chi$ acts by multiplication, while $U^\lambda$ shifts
$w$ to $\fp^\lambda w$. Thus
\[
 U^\lambda w^\chi
 =\fp^{\langle\chi,\lambda\rangle}w^\chi U^\lambda .
\]

\begin{theorem}[{\cite[Eq.~(2.6)]{schrader2019ktheoretic}}]\label{locthmk}
Let $z\colon\mathrm{Gr}_{T_{\mathbb C}}\to\cR_{T_{\mathbb C},\bN}$
denote the zero section over the affine Grassmannian of $T_{\mathbb C}$.
Composing localization at $T_{\mathbb C}$ with $z^*$ gives an injective
algebra homomorphism
$\KGroup{G}{\bN}\hookrightarrow\mathcal D_{\mathrm{loc}}^W$.
\end{theorem}

The embeddings for the matter and pure gauge theories are compatible.
Writing $\iota_N$ and $\iota_0$ for the two localization maps, we obtain
\begin{equation}\label{3.2.2}
\begin{tikzcd}
 \KGroup{G}{\bN} \arrow[r,hook] \arrow[dr,hook,"\iota_N"']
 & \KGroup{G}{0} \arrow[d,hook,"\iota_0"] \\
 & \mathcal D_{\mathrm{loc}}^W .
\end{tikzcd}
\end{equation}
Thus the difference-operator action for $\bN$ is the restriction of the
pure gauge action. The residue and divisibility conditions recalled in
\Cref{sec:A} describe its image inside this localized ring; it is on
that image that we construct the compact torus trace.


\section{Rank-one models and their spherical trace}\label{sec:algebraic-setup}
\subsection{The rank-one function space}
For $|t|<1$, write $(a;t)_\infty=\prod_{n\geq0}(1-at^n)$ and
$(t)_\infty=(t;t)_\infty$. Removing the first factor gives
$(a;t)_\infty=(1-a)(at;t)_\infty$. In particular, our multiplicative
quantum dilogarithm satisfies
\begin{equation}\label{qgamma}
 E_t(a)=\frac{1}{(-ta;t^2)_\infty},\qquad E_t(t^2a)=(1+ta)E_t(a).
\end{equation}

Write $(B,\zeta)$ for a point of $\mathbb Z\times S^1$. The integer $B$
indexes the circle $\{B\}\times S^1$, with coordinate $\zeta$. For
$0<|\fq|<1$, the map $(B,\zeta)\mapsto\fq^{-B}\zeta$
embeds this disjoint union of circles in $\mathbb C^\times$.

We consider the set of functions $\Fun$ in $\ZZ \times S^1$ spanned by
\begin{equation} \label{3.6}
\left\{ \FA{a}{b} (B,\zeta)=
\delta_{B, a} \zeta^b \frac{\left(\fq^2\right)_{\infty}}{\prod_{n=0}^{\infty}\left(1+\fq^{2 n+|a|+1} \zeta\right)} \right\}_{a,b\in \ZZ}.
\end{equation}
In particular, we define
\begin{equation} \label{eq:1}
|1\rangle= \FA{0}{0} =\delta_{B, 0} \frac{\left(\fq^2\right)_{\infty}}{\prod_{n=0}^{\infty}\left(1+\fq^{2 n+1} \zeta\right)} =\delta_{B, 0} \frac{\left(\fq^2\right)_{\infty}}{(-\fq \zeta; \fq ^2)_\infty}.
\end{equation}

\begin{definition}\label{prop:innerproduct}
For real $0<\fq<1$ we use the counting measure in $B$ and normalized
Haar measure in $\zeta$ for the Hermitian inner product. On the
vectors in \eqref{3.6} this gives
\begin{equation}\label{eq:pairing}
 \langle A_{a,b},A_{a',b'}\rangle
 =\delta_{a,a'}\oint_{S^1}\frac{d\zeta}{2\pi i\zeta}
  \frac{(\fq^2;\fq^2)_\infty^2\zeta^{b'-b}}
       {\prod_{j\ge0}|1+\fq^{2j+|a|+1}\zeta|^2}.
\end{equation}
The anti-linearity is in the first entry. Thus $\langle1|$ denotes the functional
$\psi\mapsto\langle 1,\psi\rangle$ determined by the spherical vector $|1\rangle$.
\end{definition}

From now on fix $\fq\in(0,1)$, put $\fp=\fq^2$, and write
$d\mu(\zeta)=d\zeta/(2\pi i\zeta)$ for normalized Haar measure.
For a finitely supported array $c=(c_{B,e})$ of coefficients in
the basis of \eqref{3.6}, define
\[
 f_c(B,\zeta)=\sum_{e\in\mathbb Z}c_{B,e}\zeta^e,\qquad
 h_B^+(\zeta)=\frac{(\fp;\fp)_\infty}
                   {(-\fq^{|B|+1}\zeta;\fp)_\infty}.
\]
The inner product \eqref{eq:pairing} on coefficient arrays is
\begin{equation}\label{eq:sqed-charge-inner-product}
 \langle c,d\rangle_{\fq}
 =\sum_{B\in\mathbb Z}\int_{S^1}
   \overline{f_c(B,\zeta)}\,f_d(B,\zeta)
   |h_B^+(\zeta)|^2\,d\mu(\zeta).
\end{equation}
Let $\mathcal C_{\fq}$ be the completion in this inner
product. The Fourier series is taken in $\zeta$ for each fixed $B$. The two isometries of
\cite[Section~3.2.3]{gaiotto2024schur} are given on arrays by
\begin{equation}\label{eq:sqed-weighted-fourier}
 \begin{aligned}
 (\mathcal F_{\fq}^{\pm}c)(B,\zeta)
    &=h_B^\pm(\zeta) f_c(B,\zeta),\\
 h_B^-(\zeta)
    &=\zeta^{\max(B,0)}
      \frac{(\fp;\fp)_\infty}{(-\fq^{|B|+1}\zeta^{-1};\fp)_\infty}.
 \end{aligned}
\end{equation}
In the plus realization, the image of the array supported at
$(a,b)$ with value one is $\FA{a}{b}$. The equality
$|h_B^-(\zeta)|=|h_B^+(\zeta)|$ on $S^1$ gives the same
inner product in the minus realization.

For fixed $\fq$, the weights and their reciprocals are
uniformly bounded in $B$ and $\zeta$. Indeed their moduli satisfy
\[
 \frac{(\fp;\fp)_\infty}{(-\fq;\fp)_\infty}
 \ \le |h_B^\pm(\zeta)| \le\
 \frac{(\fp;\fp)_\infty}{(\fq;\fp)_\infty}.
\]
Thus \eqref{eq:sqed-charge-inner-product} defines a norm equivalent
to the ordinary $\ell^2$ norm on arrays. Fourier inversion after
division by the weight gives the inverse on
$L^2(\mathbb Z\times S^1,d\#\,d\mu)$, where $d\#$ is counting
measure in $B$:
\begin{equation}\label{eq:sqed-weighted-fourier-inverse}
 \bigl((\mathcal F_{\fq}^{\pm})^{-1}\Psi\bigr)_{B,e}
 =\int_{S^1}\frac{\Psi(B,\zeta)}{h_B^\pm(\zeta)}
                \zeta^{-e}\,d\mu(\zeta).
\end{equation}
Consequently both transforms extend to unitary maps from
$\mathcal C_{\fq}$ onto this $L^2$ space. Their relative
multiplier $h_B^-/h_B^+$ is the complex quantum dilogarithm
$\Phi_B(\zeta)$ of \cite[Section~3.2.3]{gaiotto2024schur}. The
deformation enters through the weights and the source inner
product, while $\zeta^e$ is the $e$-th Fourier character of $S^1$.

\subsection{Operator Actions}

We write $\fq$ for the specialized deformation parameter,
$B\in\mathbb Z$ for the lattice index, and $\zeta\in S^1$ for the circle coordinate. In the
rank-one model the multiplication variable is $v=\fq^{-B}\zeta$.
Our operators $(U,V)$ and $(\widetilde U,\widetilde V)$ are the bare Weyl
pairs $(u,v)$ and $(\widetilde u,\widetilde v)$ of
\cite[Section~2.5]{gaiotto2024schur}.
Consequently, on a function written in the variable $v$, $U$ induces
$v\mapsto\fq^2v$. At $B=0$ we have $v=\zeta$, so both realizations use the unit circle as the trace contour.

Let $\mathcal M$ consist of functions $\psi(B,\zeta)$ with finite support in
$B\in\ZZ$ whose components are meromorphic in $\zeta\in\CC^\times$.
The basis vectors in \eqref{3.6} have meromorphic continuations to this
space. On $\mathcal M$ the bare Weyl operators act by
\begin{subequations}\label{eq:operators}
  \begin{align}
    U \psi(B,\zeta) &= \psi(B-1,\fq \zeta) \label{eq:U} \\
    V \psi(B,\zeta) &= \fq^{-B} \zeta \psi(B,\zeta) \label{eq:V} \\
    \widetilde{U} \psi(B,\zeta) &= \psi(B-1,\fq^{-1} \zeta) \label{eq:tildeU} \\
    \widetilde{V} \psi(B,\zeta) &= \fq^B \zeta \psi(B,\zeta) \label{eq:tildeV}
  \end{align}
\end{subequations}

We have
\begin{equation}
    \widetilde{U}^{-1} \psi(B,\zeta)=\psi(B+1,\fq \zeta)
\end{equation}
\begin{subequations}\label{eq:operator_commutators}
  \begin{align}
    UV \psi(B,\zeta) &= \zeta \fq^{2-B} \psi(B-1,\fq\zeta) \label{eq:UV_relation} \\
    VU \psi(B,\zeta) &= \zeta \fq^{-B} \psi(B-1,\fq\zeta) \label{eq:VU_relation} \\
      UV \psi(B,\zeta) &= \fq^2 VU \psi(B,\zeta) \label{eq:UVVUcomm} \\
      VU^{-1} &= \fq^2 U^{-1} V . \label{eq:VU-1}
  \end{align}
  Here \eqref{eq:VU-1} follows from a left multiplication and a right multiplication of $U^{-1}$ to \eqref{eq:UVVUcomm}.
\end{subequations}

On the support $B=a$ of $\FA{a}{b}$, multiplication by $V$ gives
\begin{equation}\label{eq:VA}
 V\FA{a}{b}=\fq^{-a}\FA{a}{b+1}.
\end{equation}

\begin{lemma}
For $a>0$,
\begin{subequations} \label{eq:UA}
\begin{align}
 \label{eq:3141}   U \FA{a}{b} = \fq ^b \FA{a+1}{b} \\
 \label{eq:3142}   U \FA{-a}{b} = \fq^b (1+ \fq V) \FA{-a+1}{b}.
 \end{align}
 \end{subequations}
\end{lemma}

\begin{proof}
By \eqref{eq:U}, applying $U$ raises the support by one and replaces
$\zeta^b$ by $\fq^b\zeta^b$. For input degree $a\geq0$, the shifted
denominator in \eqref{3.6} is exactly that of $\FA{a+1}{b}$.
For input degree $-a$ with $a\geq1$, the denominator of $\FA{1-a}{b}$
has one additional factor $1+\fq^a\zeta$. On $B=1-a$ this equals
$1+\fq V$, proving \eqref{eq:3142}.
\end{proof}
\subsection{\texorpdfstring{The rank-one algebras $\KGroup{\CC^*}{0}$ and $\KGroup{\CC^*}{\CC}$}{The pure and single-weight rank-one algebras}}
We denote the following automorphism on $\cF(\ZZ \times \CC)$ as $\rho$.
\begin{equation}
\rho\left(\FA{-a}{-b}\right)=\FA{a}{b} \quad \rho\left(\FA{a}{b}\right)=\FA{-a}{-a-b} \quad a \geq 0
\end{equation}

Therefore

\begin{equation}
    \rho ^2 \left(\FA{a}{b}\right) = \FA{a}{a+b}
\end{equation}

The quantum K-theoretic Coulomb branch $\KGroup{\CC^*}{0}$ is isomorphic to a quantum torus algebra \(\mathcal{Q}_\fq[\mathbb{Z}^2]\), generated by the invertible elements $u,v$ with the relation $uv = \fq^2 vu$.

Equivalently, the quantized K-theoretic Coulomb branch algebra is the associative algebra generated by $v^{\pm1}$ and $u_\pm$, with the relations 

\begin{subequations}\label{eq:u_relations}
  \begin{align}
    u_{+} u_{-} &= 1 \label{eq:u+u-} \\
    u_{-} u_{+} &= 1 \label{eq:u-u+} \\
    u_{\pm} v &= \fq^{\pm 2} v u_{\pm} \label{eq:u_pm_vpure}
  \end{align}
\end{subequations}

Let \( R = \mathbb{Z}[\fq^{\pm 1}, v^{\pm 1}] \) be the ring of Laurent polynomials in \( \fq \) and \( v \). The single-weight torus localization formula, in the normalization of \eqref{eq:4.21}, gives $\KGroup{\CC^*}{\CC}$ as the algebra generated by $R$ and $u_\pm$ with the following relations:  

\begin{subequations}\label{eq:u_v_relations}
  \begin{align}
    u_{+} u_{-} &= 1 + \fq v \label{eq:u+u-_with_v} \\
    u_{-} u_{+} &= 1 + \fq^{-1} v \label{eq:u-u+_with_v} \\
     u_{\pm} v &= \fq^{\pm 2} v u_{\pm} \label{eq:u_pm_v} 
  \end{align}
\end{subequations}
Therefore, \begin{equation}
u_{+}^k u_{-}^k=\left(1+\fq^{2 k-1} v\right) \cdots(1+\fq v) \quad u_{-}^k u_{+}^k=\left(1+\fq^{-2 k+1} v\right) \cdots (1+\fq^{-1} v).
\end{equation}

Alternatively, we consider the ring $\ZZ [\fq^{\pm1}]$ and the quantized K-theoretic Coulomb branch algebra
has a basis as a free module over this ring.
This basis is composed of $d_{a,b}$'s such that
\begin{equation} \label{eq:dab}
d_{a, b} \equiv \fq^{-a b} u_{+}^a v^b \quad d_{-a, b} \equiv \fq^{a b} u_{-}^a v^b \quad a \geq 0 .
\end{equation}

\subsection{Operator Representation}\label{sec:abelian-representation}

We use $\ac$ for the left action and $\bac$ for the right action, so
$\bac(xy)=\bac(y)\bac(x)$. Both actions are defined on $\mathcal M$.
For the single-weight algebra the dressed actions preserve the vacuum
orbit $\Fun$, as proved in \Cref{thm:rank-one-vacuum-bimodule}.

\begin{definition}
 In the notation of \eqref{eq:operators}, the pure gauge algebra $\KGroup{\CC^*}{0}$ acts on $\mathcal M$ from the left by
\begin{subequations}\label{eq:pure-holomorphic}
 \begin{align}
     u_\pm \mapsto U^{\pm1}  ,\\
      v \mapsto V  ,
    \end{align}
\end{subequations}
and from the right by
\begin{subequations}\label{eq:pure-antiholomorphic}
  \begin{align}
    u_\pm \mapsto \widetilde{U}^{\pm1}  ,\\
      v \mapsto \widetilde{V}.
  \end{align}
\end{subequations}
\end{definition}
\begin{lemma}
 The above is well-defined since, for the holomorphic representation, by definition, \eqref{eq:u+u-} and \eqref{eq:u-u+} are preserved.
\eqref{eq:operator_commutators} shows that 
\eqref{eq:u_pm_vpure} is preserved under this representation. The antiholomorphic representation can be shown similarly.
\end{lemma}

\begin{proposition} \label{pp:4.2}
    There exists a holomorphic operator representation $\alpha_C$ of $\KGroup{\CC^*}{\CC}$ by
    \begin{subequations}\label{eq:one-flavor-holomorphic}
  \begin{align}
 u_+ & \mapsto U \label{map:1} ,\\
     u_- &\mapsto  \left(1+\fq^{-1} V \right) U^{-1} , \label{map:2} \\
      v &\mapsto V\label{map:3},
  \end{align}
\end{subequations}
and an antiholomorphic $\bar{\alpha}_C$ operator representation by
\begin{subequations}\label{eq:one-flavor-antiholomorphic}
  \begin{align}
    u_+ & \mapsto (1+ \fq^{-1} \widetilde{V}) \widetilde{U} , \label{map:21} \\
      u_- & \mapsto \widetilde{U}^{-1} \label{map:11}, \\
    v & \mapsto \widetilde{V}. \label{map:31}
  \end{align}
\end{subequations}
\end{proposition}

\begin{proof}
The Weyl relation $UV=\fq^2VU$ gives
\[
 U(1+\fq^{-1}V)U^{-1}=1+\fq V,
 \qquad ((1+\fq^{-1}V)U^{-1})U=1+\fq^{-1}V.
\]
The same relation gives the required commutations with $V$.
For the right action, products are read in reverse order and
$\widetilde U^{-1}\widetilde V\widetilde U=\fq^2\widetilde V$,
which gives the two products and the commutations with $\widetilde V$.
\end{proof}

\begin{lemma} \label{lm3}
\begin{align}
  \label{eq:alpha1}  \ac(u_+ )\I = \bac( u_+ )\I \\ \label{eq:alpha12}  \ac (u_-) \I = \bac( u_-) \I   \\ \label{eq:alpha13} \ac(v )\I = \bac( v )\I 
\end{align}
\end{lemma}

\begin{proof}
Write $h(\zeta)=(\fq^2)_\infty E_{\fq}(\zeta)$, so that
$\I=\delta_{B,0}h(\zeta)$. For $u_+$ both actions are supported at $B=1$,
where their values agree by \eqref{qgamma}:
\[
 h(\fq\zeta)=(1+\zeta)h(\fq^{-1}\zeta).
\]
For $u_-$ the support is $B=-1$, and the same cancellation gives the
identity in reverse order. For $v$ both actions multiply by $\zeta$ at $B=0$.
\end{proof}

For $a>0$, \Cref{pp:4.2} and \eqref{eq:dab} give the following
formulas, with the order of factors reversed in the right action:
\begin{align}
    \ac (d_{a,b} ) & = \fq ^{-ab} U^aV^b \label{eq:4.18}
    \\ \ac (d_{-a,b}) & = \fq^{ab} \left( \left(1+\fq^{-1} V\right) U^{-1} \right)^a V^b 
    \label{eq:4.19} \\
    \bac (d_{a,b}) & = \fq^{-ab} \widetilde{V}^b \left( \left(1+\fq^{-1} \widetilde{V}\right) \widetilde{U} \right)^a \\
     \bac (d_{-a,b} ) & = \fq^{ab} \widetilde{V}^b (\widetilde{U}^{-1})^a.
\end{align}

\begin{lemma}
For all $a,b\in\mathbb Z$, the action on the spherical vector is
\begin{equation}\label{eq:822}
 \ac(d_{a,b})\I=\FA{a}{b}.
\end{equation}
\end{lemma}
\begin{proof}
Since $\I=\FA{0}{0}$ is supported at $B=0$, we have
$V^b\I=\FA{0}{b}$. For $c\geq0$, substitution in \eqref{3.6} gives
$U\FA{c}{b}=\fq^b\FA{c+1}{b}$, including the first step $c=0$.
Hence for $n\geq0$,
\[
 \ac(d_{n,b})\I=\fq^{-nb}U^n\FA{0}{b}=\FA{n}{b}.
\]
For negative shifts put $T=(1+\fq^{-1}V)U^{-1}$.
If $c\leq0$, then $U^{-1}\FA{c}{b}$ is supported at $B=c-1$.
Replacing $\zeta$ by $\fq^{-1}\zeta$ in \eqref{3.6} gives
\[
 U^{-1}\FA{c}{b}
 =\frac{\fq^{-b}}{1+\fq^{-c}\zeta}\,\FA{c-1}{b}.
\]
On this sector $1+\fq^{-1}V=1+\fq^{-c}\zeta$,
so cancellation gives $T\FA{c}{b}=\fq^{-b}\FA{c-1}{b}$.
Iterating from $c=0$ yields
$\ac(d_{-n,b})\I=\fq^{nb}T^n\FA{0}{b}=\FA{-n}{b}$.
\end{proof}

\begin{theorem}[The rank-one vacuum bimodule]\label{thm:rank-one-vacuum-bimodule}
For the specialized one-weight algebra $\KGroup{\CC^*}{\CC}$ with $0<\fq<1$, the map
$y\mapsto\ac(y)\I$ identifies the regular $\KGroup{\CC^*}{\CC}$-bimodule with
$\Fun$. In particular, $\Fun$ is invariant under both algebra actions:
on the vector corresponding to $y$, the left action of $x$ gives the
vector corresponding to $xy$, and the right action gives that of $yx$.

\end{theorem}
\begin{proof}
By \eqref{eq:822} the vacuum map sends the basis $d_{a,b}$ to the
basis $\FA{a}{b}$ of $\Fun$. It intertwines left multiplication with
$\ac$ by the representation law. For each generator $x$, commutation
of the two actions and \Cref{lm3} give
$\bac(x)\ac(y)\I=\ac(y)\ac(x)\I=\ac(yx)\I$.
The right action law extends this identity to all $x\in\KGroup{\CC^*}{\CC}$.
\end{proof}

Now we discuss the rank-one Fourier operator.
Under the identification \eqref{eq:822}, the permutation induced by $\rho$
on the basis $\FA{a}{b}$ sends $d_{a,b}$ to $d_{-a,-b-\max(a,0)}$.
We denote its complex-linear extension by $\rho_{\mathrm{lin}}$. The spectral
realization of this permutation on the dense span of the
$\FA{a}{b}$ is
\begin{equation}\label{eq:sqed-fourier-operator}
 (\mathcal R_{\fq}\Psi)(B,\zeta)
   =\Phi_{-B}(\zeta)^{-1}\Psi(-B,\zeta^{-1}),
 \qquad
 \Phi_B(\zeta)=\zeta^{\max(B,0)}
       \frac{h_B^+(\zeta^{-1})}{h_B^+(\zeta)}.
\end{equation}
Indeed, \eqref{eq:822} identifies $d_{a,b}$ with
$\delta_{B,a}\zeta^b h_a^+(\zeta)$, and applying
\eqref{eq:sqed-fourier-operator} gives $\FA{-a}{-b-\max(a,0)}$.
Since $\Phi_B=h_B^-/h_B^+$ has modulus one on $S^1$ and
$(B,\zeta)\mapsto(-B,\zeta^{-1})$ preserves the product measure,
$\mathcal R_{\fq}$ extends to a unitary operator. It fixes
the vacuum, and its square acts by multiplication by $\zeta^B$.

The basis permutation above defines the algebra automorphism
$\rho_{\mathrm{lin}}$ of \cite[Sections~3.2.2--3.2.5]{gaiotto2024schur}.
Under the identification of \Cref{thm:rank-one-vacuum-bimodule}, it carries left and right multiplication by $a$
to left and right multiplication by $\rho_{\mathrm{lin}}(a)$, respectively.
Thus on the basis span,
\begin{equation}\label{eq:sqed-fourier-conjugation}
 \begin{aligned}
 \mathcal R_{\fq}\,\alpha_C(a)\,\mathcal R_{\fq}^{-1}
   &=\alpha_C(\rho_{\mathrm{lin}}(a)),\\
 \mathcal R_{\fq}\,\bar\alpha_C(a)\,\mathcal R_{\fq}^{-1}
   &=\bar\alpha_C(\rho_{\mathrm{lin}}(a)).
 \end{aligned}
\end{equation}
By \eqref{eq:dab} and \eqref{eq:u_v_relations}, its values on the generators are
\[
 \rho_{\mathrm{lin}}(u_+)=d_{-1,-1}=\fq v^{-1}u_-,
 \qquad \rho_{\mathrm{lin}}(u_-)=u_+,
 \qquad \rho_{\mathrm{lin}}(v)=v^{-1}.
\]

The three-dimensional limit of these conjugation identities is computed in \Cref{sec:rank-one-limit}.

\subsection{Twisted Trace}\label{sec:twisted-trace}
In this section, we give a definition of the twisted trace on a graded algebra and give a twisted trace for K-theoretic Coulomb branches.

\begin{definition} \label{794}
For an algebra \(\mathcal{A}\) and an automorphism \( \om \) of \(\mathcal{A}\), a linear map \(T: \mathcal{A} \to \mathbb{C}\) is called a \(\om \)-twisted trace if it satisfies:
\begin{equation} \label{820}
T(ab) = T(\om(b)a ) \quad \text{for all } a, b \in \mathcal{A}.
\end{equation}
\end{definition}

We use $g$ or $\Omega$ for the linear automorphism in this trace
identity. In the Schur-double convention of \cite[Section~2]{gaiotto2024schur},
$\rho$ instead denotes the antilinear map relating the commuting
actions by $\widetilde W_a^\dagger=W_{\rho(a)}$. When the trace is
realized by this spherical pairing, its cyclicity automorphism is
$g=\rho^2$ and the pairing is $I(a,b)=\operatorname{Tr}(\rho(a)b)$.
Thus matching a cyclicity formula with a Schur pairing also requires
identifying the adjoint relation in the given representation.

For the specialized $\fq$-Weyl algebra representing $\KGroup{\CC^*}{\CC}$, with the representation $\alpha_C, \bar{\alpha}_C$, the automorphism is the  \( \g = \alpha_C (\om) \) 
where $k$ is the dimension of $\bN$. It acts as follows:
\begin{equation} \label{5.2}
\g(u_+) = \fq^{k} v^{k} u_+, \quad \g(u_-) = \fq ^{k}  v^{-k} u_-, \quad \g(v) = v.
\end{equation}

A different convention of defining the twisted trace is given by \cite[page 1]{klyuev2024} by $T(ab) = T(b \om(a) )$ instead of \cref{820}. To make this hold, we may replace the map $\g$ in \cref{5.2} with the inverse of it.




\begin{theorem}\label{3.3.7}
For $G=\mathbb C^*$ with one matter weight $+1$, let
$\operatorname{Tr}(b)=\langle1|\alpha_C(b)|1\rangle$.
This is a twisted trace with the automorphism \eqref{5.2} for $k=1$.
On the basis \eqref{eq:dab} the formula is
\begin{equation}\label{6.5}
 \operatorname{Tr}(d_{a,b}d_{a',b'})
 =\delta_{a,-a'}\oint_{S^1}\frac{d\zeta}{2\pi i\zeta}\,
 \frac{(\fq^2;\fq^2)_\infty^2\zeta^{b+b'+[-a]_+}}
      {\prod_{j\ge0}|1+\fq^{2j+|a|+1}\zeta|^2}.
\end{equation}
\end{theorem}
\begin{proof}
An operator of shift degree $a+a'$ has zero spherical matrix
coefficient unless $a'=-a$. For a balanced product, use the spherical trace case of
\Cref{prop:torus-trace} with $x(v)=v$ and $\lambda=a$. In the left-coefficient convention the Weyl-ordered
element $d_{a,b}$ is $\fq^{ab}v^bM_a$. On the centered contour
$\fq^{ab}(\fq^{-a}\zeta)^b=\zeta^b$. The same cancellation for the
second element leaves \eqref{6.5}. The automorphism of
\eqref{3.1110} multiplies shift $\lambda$ by $\fq^{\lambda^2}v^\lambda$,
so at $\lambda=\pm1$ it gives exactly \eqref{5.2} for $k=1$.
Twisted cyclicity follows from the torus contour proof.
\end{proof}

For $G=(\mathbb C^\times)^n$ with one standard matter character per factor
and trivial flavor parameters, the measure and twist factor over the $n$
circles, so the trace is the tensor product of the rank-one traces of
\Cref{3.3.7}.

\subsection{The three-dimensional limit in rank one}\label{sec:rank-one-limit}

For the pure torus $T_{\mathbb C}=\mathbb C^\times$ with $\bN=0$,
take the spherical vector $\Omega_\fq(B,\zeta)=c_\fp\delta_{B,0}$,
where $\fp=\fq^2$ and $c_\fp=(\fp;\fp)_\infty$.
For each fixed $0<\fq<1$, its squared norm is
\[
 \sum_{B\in\mathbb Z}\int_{S^1}|\Omega_\fq(B,\zeta)|^2\,d\mu(\zeta)
   =c_\fp^2\int_{S^1}1\,d\mu=c_\fp^2.
\]
Only $B=0$ contributes, and $S^1$ has normalized Haar measure one.
In the three-dimensional realization of the same pure torus theory,
the continuous variable is $\sigma\in\mathfrak t_{\mathbb R}\simeq\mathbb R$
with Lebesgue measure. There are no roots or weights of $N$, so the corresponding
function is constant in $\sigma$ for $B=0$ and vanishes for $B\ne0$.
Taking the constant to be one gives
\[
 \sum_{B\in\mathbb Z}\int_{\mathbb R}|\delta_{B,0}|^2\,d\sigma
   =\int_{\mathbb R}1\,d\sigma=\infty .
\]

The change of measure is visible in the angular coordinate
$\fp=e^{-\varepsilon}$, $\zeta=-\fp^{-i\sigma}$. One turn of the circle
corresponds to $I_\varepsilon=(-\pi/\varepsilon,\pi/\varepsilon]$,
with $d\mu=\varepsilon\,d\sigma/(2\pi)$. Thus the unit vector
$\Omega_\fq/c_\fp$, transported isometrically to Lebesgue measure and
extended by zero outside $I_\varepsilon$, has $B=0$ component
$\sqrt{\varepsilon/(2\pi)}\,\mathbf 1_{I_\varepsilon}$.
Its squared norm stays one, while its squared mass on any fixed
bounded interval tends to zero as $\varepsilon\to0$. Keeping unit
amplitude instead gives squared Lebesgue norm
$|I_\varepsilon|=2\pi/\varepsilon$, which tends to infinity as $\varepsilon\to0$.

In these coordinates $\fq\zeta(\sigma)=\zeta(\sigma+i/2)$, so $U$ acts by
$(\sigma,B)\mapsto(\sigma+i/2,B-1)$ on the arguments of a wavefunction.
This is the shift induced by multiplication by the coordinate on
$\mathbb C^\times$ under the Mellin transform
\cite[Eq.~(3.9) and Lemma~3.6]{zhang2025analytical}.
The pure torus gives the divergent vacuum integral above. To see the
three-dimensional twisted-trace density, take one matter weight $+1$
with flavor parameter $1$. Put $z=\tfrac12-i\sigma$. By the product
formula for the $\fp$-gamma function, the vacuum density on $B=0$ satisfies
\[
 (1-\fp)c_\fp^2|E_\fq(\zeta)|^2
   =|\Gamma_\fp(z)|^2 \longrightarrow |\Gamma(z)|^2
   =\frac{\pi}{\cosh(\pi\sigma)} .
\]
Thus at zero FI parameter the density of
$2\pi(1-\fp)\operatorname{Tr}/\varepsilon$ with respect to $d\sigma$
converges pointwise, for the identity insertion, to the density in
\cite[Eq.~(3.42)]{zhang2025analytical}.

For the same one-weight theory, set $F(B,\sigma)=(1-\fp)^{1/2+i\sigma}\Psi(B,-\fp^{-i\sigma})$. The rescaled operators
$(1-\fp)^{-1/2}U$ and $(1-\fp)^{-1/2}\widetilde U^{-1}$ act by the shifts
$(B-1,\sigma+i/2)$ and $(B+1,\sigma+i/2)$, respectively. By
\eqref{eq:operators} and \Cref{pp:4.2}, the corresponding rescalings of
$(1+\fq^{-1}V)U^{-1}$ and
$(1+\fq^{-1}\widetilde V)\widetilde U$ act by
\[
 \frac{1-\fp^{-(B+1)/2-i\sigma}}{1-\fp}F(B+1,\sigma-i/2),
 \qquad
 \frac{1-\fp^{-(1-B)/2-i\sigma}}{1-\fp}F(B-1,\sigma-i/2).
\]
As $\varepsilon\downarrow0$, their coefficients tend to $-((B+1)/2+i\sigma)$ and
$-((1-B)/2+i\sigma)$. Under the angular--radial Mellin transform with
kernel $e^{-iB\theta}r^{1/2-i\sigma}$ and measure
$(dr/r)(d\theta/2\pi)$, where $z=\sqrt r\,e^{i\theta}$, multiplication
by $z,\bar z$ gives the first two shifts. Integration by parts gives
the latter two limiting formulas for $-\partial_z$ and
$-\partial_{\bar z}$, for instance on smooth functions compactly
supported away from $z=0$. Thus the coefficientwise limit is
\[
 (1-\fp)^{-1/2}\Bigl(
 U,\,(1+\fq^{-1}V)U^{-1},\,
 \widetilde U^{-1},\,(1+\fq^{-1}\widetilde V)\widetilde U
 \Bigr)
 \;\leadsto\;
 (z,-\partial_z,\bar z,-\partial_{\bar z}).
\]
Since $V,\widetilde V\to-1$ in this chart,
\eqref{eq:sqed-fourier-conjugation} gives
$z\mapsto\partial_z$, $\partial_z\mapsto-z$,
$\bar z\mapsto-\partial_{\bar z}$, and
$\partial_{\bar z}\mapsto\bar z$.
These are the conjugation identities of the planar Fourier operator
\[
 (\mathcal R f)(z)=\frac{1}{\pi}\int_{\CC}
       e^{zw-\bar z\bar w}f(w)\,d^2w.
\]
For $f\in\mathcal S(\CC)$, differentiate the kernel $K=e^{zw-\bar z\bar w}$
in $z,\bar z$ and integrate by parts in $w,\bar w$, using
\[
 (\partial_z K,\partial_{\bar z}K,-\partial_w K,-\partial_{\bar w}K)
   =(w,-\bar w,-z,\bar z)K.
\]

\section{Torus gauge groups}\label{sec:general-abelian}

\subsection{Difference operators and multiplication}\label{s6}

With $\fp=\fq^2$, let $\Lambda$ be the cocharacter
lattice of a complex torus $T_{\mathbb C}$, let $T$ be its compact
torus, and write $\Lambda^\vee$ for the character lattice. For
a coefficient function $f$ on $T_{\mathbb C}$, write $f(V)$ for the
multiplication operator on functions of $(B,\zeta)\in\Lambda\times T$,
\[
 (f(V)\psi)(B,\zeta)=f(\fq^{-B}\zeta)\psi(B,\zeta).
\]
In particular, the character $v\mapsto v^\chi$ acts by $V^\chi$.
This operator and the shift
\begin{equation}\label{3.902}
 (U^\lambda\psi)(B,\zeta)=\psi(B-\lambda,\fq^\lambda\zeta)
\end{equation}
satisfy $U^\lambda V^\chi=\fp^{\langle\chi,\lambda\rangle}V^\chi U^\lambda$.
Here $\fq^\lambda\zeta$ is a point of the complex torus. We use functions
with finite support in $B$ and meromorphic dependence on the complex
torus coordinate for this algebraic action. The trace below uses
restriction to the compact torus.

Write the matter representation as
$N=\bigoplus_{\nu=1}^m \mathbb C_{\omega_\nu}$, with $\omega_\nu\in\Lambda^\vee$.
The index $\nu$ labels the one-dimensional summands, so summands with the
same weight are counted separately. Let $\mu_\nu$ be the flavor parameter
of the $\nu$-th summand. For $v\in T_{\mathbb C}$ and $\lambda\in\Lambda$, put
\[
 x_\nu(v)=\mu_\nu v^{\omega_\nu},\qquad
 a_\nu(\lambda)=\langle\omega_\nu,\lambda\rangle\in\mathbb Z.
\]
Thus $x_\nu(\fq^\lambda v)=\fq^{a_\nu(\lambda)}x_\nu(v)$. Define
\begin{equation}\label{eq:4.21}
 A_\lambda(v)=\prod_{\nu=1}^m\ \prod_{a_\nu(\lambda)\le j<0}
      (1+\fq^{2j+1}x_\nu(v)),\qquad M_\lambda=A_\lambda(V)U^\lambda .
\end{equation}
Empty products are $1$. The $M_\lambda$ are the torus monopole operators.
For a single weight $+1$ with $\mu=1$, the generators $u_+,u_-$ act
by $M_1=U$ and $M_{-1}=(1+\fq^{-1}V)U^{-1}$, respectively.
For the $\nu$-th summand, each mode $j\in\mathbb Z$ with
$a_\nu(\lambda)\le j<0$ contributes the exterior class
$1+\fq^{2j+1}x_\nu(v)$ to \eqref{eq:4.21}.
See \cite[Section~2.3]{schrader2019ktheoretic} for the fixed-point
localization construction in the quiver convention used below.

The products in this realization are
\begin{equation}\label{eq:3.4.20}
 M_\lambda M_\sigma
 =C_{\lambda,\sigma}(V)M_{\lambda+\sigma},\qquad
 C_{\lambda,\sigma}(v)
 =\frac{A_\lambda(v)A_\sigma(\fp^\lambda v)}{A_{\lambda+\sigma}(v)}.
\end{equation}
To verify that the coefficient is a Laurent polynomial, consider a
single weight and write $a=a_\nu(\lambda)$ and $b=a_\nu(\sigma)$.
The numerator uses the integer intervals $[a,0)$ and $[a+b,a)$
when the respective lower endpoints are smaller than the upper
endpoints. Their multiset union contains $[a+b,0)$ when $a+b<0$.
This proves polynomial divisibility, and multiplication in the
ambient difference algebra proves associativity. For a fixed
$\lambda$, the Laurent-polynomial multiples of $M_\lambda$ form the
homogeneous piece with shift $U^\lambda$. Independence of distinct
shifts gives a direct sum decomposition. In particular, the
multiplication involves both coweights $\lambda$ and $\sigma$.

An action of the opposite difference algebra is obtained by reversing
products and replacing
$(U^\lambda,V^\chi)$ by $(\widetilde U^\lambda,\widetilde V^\chi)$,
where $\widetilde U^\lambda$ shifts $(B,\zeta)$ to
$(B-\lambda,\fq^{-\lambda}\zeta)$ and
$\widetilde V^\chi$ multiplies by $(\fq^B\zeta)^\chi$. The tilde pair
satisfies the opposite Weyl relation and commutes with the first
pair. Under this substitution $M_\lambda=A_\lambda(V)U^\lambda$
maps to $\widetilde U^\lambda A_\lambda(\widetilde V)$. This gives
$\widetilde U$ for $M_1$ in the single-weight example. The vacuum
bimodule of \Cref{pp:4.2} uses the right action
$\bar\alpha_C(u_+)=(1+\fq^{-1}\widetilde V)\widetilde U$.

\subsection{The torus trace}\label{sec:torus-trace}

Assume $0<\fq<1$ and $|\mu_\nu|=1$. Put
\[
 P(v)=\prod_\nu E_\fq(x_\nu(v))E_\fq(x_\nu(v)^{-1}),\qquad
 d^\times v=\prod_i\frac{dv_i}{2\pi i v_i}.
\]
Write the difference-operator image of $a$ as
$\sum_\lambda h_\lambda(V)U^\lambda$. In this realization the spherical trace is
the vacuum matrix coefficient
\begin{equation}\label{def996}
 \operatorname{Tr}_0(a)=\langle\Omega,a\Omega\rangle
 =(\fp;\fp)_\infty^{2\operatorname{rk}\Lambda}
       \int_T P(v)h_0(v)\,d^\times v .
\end{equation}
Here the inner product uses counting measure on $\Lambda$ and normalized
Haar measure on $T$, and the vacuum is
\[
 \Omega(B,\zeta)=\delta_{B,0}(\fp;\fp)_\infty^{\operatorname{rk}\Lambda}
                 \prod_\nu E_\fq(x_\nu(\zeta)).
\]
Only the zero-shift coefficient $h_0$ contributes because $\Omega$ is
supported on $B=0$. The flavor characters remain parameters of the algebra.

For $\eta\in\Lambda^\vee$, let $\mathbb C_\eta$ be the one-dimensional
representation of $T_{\mathbb C}$ on which $v$ acts by the scalar
$v^\eta$ (in rank one, $\eta\in\mathbb Z$). Multiplication by its
character acts on functions by
\[
 (V^\eta\psi)(B,\zeta)=(\fq^{-B}\zeta)^\eta\psi(B,\zeta).
\]
Inserting the character on the left defines
$\operatorname{Tr}_\eta(a):=\operatorname{Tr}_0(v^\eta a)
=\langle\Omega,V^\eta a\Omega\rangle$.

\begin{proposition}\label{prop:torus-trace}
For $a$ with difference-operator image $\sum_\lambda h_\lambda(V)U^\lambda$, the functional
$\operatorname{Tr}_\eta$ is given by
\[
 \operatorname{Tr}_\eta(a)
 =(\fp;\fp)_\infty^{2\operatorname{rk}\Lambda}
       \int_T v^\eta P(v)h_0(v)\,d^\times v .
\]
The trivial character ($\eta=0$) recovers \eqref{def996}.
The functional $\operatorname{Tr}_\eta$ is $g_\eta$-twisted in the
convention of \eqref{820}, with
\begin{equation}\label{3.1110}
 g_\eta(h(V)U^\lambda)
 =\fp^{\langle\eta,\lambda\rangle}
   \prod_\nu \fq^{a_\nu(\lambda)^2} x_\nu(V)^{a_\nu(\lambda)}
       h(V)U^\lambda .
\end{equation}
For fixed $\lambda$, write $a_\nu=a_\nu(\lambda)$ and put $[x]_+=\max(x,0)$.
For Laurent polynomials $f,h$, the centered formula is
\begin{align}
 &\frac{\operatorname{Tr}_\eta(f(V)M_\lambda h(V)M_{-\lambda})}
             {(\fp;\fp)_\infty^{2\operatorname{rk}\Lambda}}
 =\fq^{-\langle\eta,\lambda\rangle}
 \int_T \zeta^\eta f(\fq^{-\lambda}\zeta)h(\fq^\lambda\zeta)
       \prod_\nu\Bigl[x_\nu(\zeta)^{[-a_\nu]_+}\notag\\
 &\hspace{10mm}\times
       E_\fq(\fq^{|a_\nu|}x_\nu(\zeta))
       E_\fq(\fq^{|a_\nu|}x_\nu(\zeta)^{-1})\Bigr]\,d^\times\zeta .
 \label{eq:centered-flavored}
\end{align}
\end{proposition}

\begin{proof}
The identity $E_\fq(\fp x)=(1+\fq x)E_\fq(x)$ gives
\[
 \frac{P(\fp^\lambda v)}{P(v)}
       =\prod_\nu \fq^{a_\nu(\lambda)^2}x_\nu(v)^{a_\nu(\lambda)}.
\]
The multiplier for $g_\eta$ is thus the ratio of
$v^\eta P(v)$ at $\fp^\lambda v$ and at $v$. These ratios satisfy the
multiplicative cocycle identity for successive shifts, and in
\eqref{3.1110} they are Laurent units. This proves that $g_\eta$
preserves the algebra and has an inverse.

To check cyclicity it suffices to pair opposite shifts. Set
$y=\fp^\lambda v$ in the integral for the ordered product with
first shift $\lambda$. Its coefficient on the moved contour is
\[
 f(\fp^{-\lambda}y)h(y)A_\lambda(\fp^{-\lambda}y)A_{-\lambda}(y).
\]
Fix a summand $\nu$ and write $a=a_\nu(\lambda)$. If $a>0$,
returning the contour to $T$ crosses the inward poles of this summand at $x_\nu(y)=-\fq^{2j+1}$,
$0\le j<a$. They are canceled by $A_{-\lambda}(y)$. For $a<0$,
the outward poles occur at $x_\nu(y)=-\fq^{-2j-1}$, $0\le j<-a$,
and are canceled by $A_\lambda(\fp^{-\lambda}y)$. The cancellation
holds factor by factor along the homotopy $\fp^{t\lambda}T$,
$0\le t\le1$. The ratio of the transported density to the
original density is exactly the multiplier for $g_\eta$ on
the second shift $-\lambda$. This proves cyclicity.

For \eqref{eq:centered-flavored}, deform the original contour by
half the same radial displacement, using $v=\fq^{-\lambda}\zeta$.
The same canceled factors justify this deformation. When $a\ge0$,
the factor $A_{-\lambda}(\fp^\lambda v)$ cancels the first $a$
factors of $E_\fq(\fq^{-a}x_\nu(\zeta))$. When $a=-d<0$, the
factors $1+\fq^{d-2j-1}x_\nu(\zeta)$ for $0\le j<d$ are rewritten
as $\fq^{d-2j-1}x_\nu(\zeta)(1+\fq^{2j+1-d}/x_\nu(\zeta))$.
Their scalar powers of $\fq$ multiply to $1$, and the remaining
factors cancel the first $d$ terms of $E_\fq(\fq^{-d}/x_\nu(\zeta))$.
This leaves $x_\nu(\zeta)^d$. Multiplication over the weights
gives the centered formula.
\end{proof}

\begin{remark}[Wilson lines]
In gauge theory, the representation $\mathbb C_\eta$ labels the
\emph{Wilson line} of electric charge $\eta$
\cite[Section~2.8]{gaiotto2024schur}. In the difference-operator
realization, its \emph{Wilson operator} is $V^\eta$. Inserting this line in the spherical trace gives
$\operatorname{Tr}_\eta$.
\end{remark}

\subsection{Cyclicity of the torus spherical vector}

\begin{theorem}\label{thm:torus-vacuum-cyclic}
Let $0<\fq<1$ and let $|\mu_\nu|=1$ for each of the finitely many
matter weights. Let $\KGroup{T_{\mathbb C}}{\bN}$ denote the specialized Coulomb
branch algebra for $T_{\mathbb C}$ acting over $\mathbb C$ as in
\Cref{s6}. Equip $\mathcal H=L^2(\Lambda\times T)$ with counting
measure on $\Lambda$ and normalized Haar measure on $T$.
The orbit of the spherical vector $\Omega$ representing $\operatorname{Tr}_0$ in
\eqref{def996} satisfies
\[
 \overline{\KGroup{T_{\mathbb C}}{\bN}\Omega}^{\,\mathcal H}=\mathcal H.
\]
For each $\lambda\in\Lambda$ the monopole vector is given by
\[
 (M_\lambda\Omega)(B,\zeta)=\delta_{B,\lambda}h_\lambda(\zeta),
 \qquad
 h_\lambda(\zeta)=(\fp;\fp)_\infty^{\operatorname{rk}\Lambda}
              \prod_\nu E_\fq\!\left(\fq^{|a_\nu(\lambda)|}x_\nu(\zeta)\right).
\]
\end{theorem}

\begin{proof}
The shift $U^\lambda$ moves the support of $\Omega$ from $B=0$ to
$B=\lambda$. On this sector $v=\fq^{-\lambda}\zeta$, and the shifted
vacuum is evaluated at $\fq^\lambda\zeta$. Thus a weight with
$a=\langle\omega_\nu,\lambda\rangle$ and $x=x_\nu(\zeta)$ contributes
\[
 \left(\prod_{a\le j<0}(1+\fq^{2j+1-a}x)\right)E_\fq(\fq^a x)
       = E_\fq(\fq^{|a|}x).
\]
For $a\ge0$ the product is empty. For $a<0$ the equality follows by
iterating $E_\fq(\fq^2z)=(1+\fq z)E_\fq(z)$ exactly $-a$ times, before
restricting to $T$. Multiplication over the weights gives $h_\lambda$.

On $T$ every $x_\nu(\zeta)$ has modulus one. Since $E_\fq$ is holomorphic
and nowhere zero on a neighborhood of the closed unit disk, the functions
$h_\lambda$ and $1/h_\lambda$ are uniformly bounded on $T$ over all
$\lambda$. For $\chi\in\Lambda^\vee$, the vector
$V^\chi M_\lambda\Omega$ restricts on the $\lambda$-sector to
$\fq^{-\langle\chi,\lambda\rangle}\zeta^\chi h_\lambda(\zeta)$.
By the homogeneous decomposition in \Cref{s6}, every orbit vector is
a finite linear combination of these vectors and belongs to $\mathcal H$.
The characters $\zeta^\chi$ span a dense subspace of $L^2(T)$, and
multiplication by $h_\lambda$ is boundedly invertible there. Hence the
orbit closure contains $L^2(T)$ supported on each $\lambda$-sector.
Their Hilbert direct sum is $\mathcal H$.
\end{proof}

\section{Linear type \texorpdfstring{\(A\)}{A} quivers}\label{sec:A}

\subsection{Localization and the dressed generators}

Let $V_i$ and $W_i$ be the gauge and framing spaces on an oriented
linear quiver, with $d_i=\dim V_i$, $G=\prod_i GL(V_i)$, and
\[
 N=\bigoplus_i\operatorname{Hom}(W_i,V_i)
      \oplus\bigoplus_{i\to j}\operatorname{Hom}(V_i,V_j).
\]
Write $w_{i,r}$ for the torus coordinates in block $i$. For a coefficient
$f(w)$ we continue to write $f(V)$ for multiplication by $f(\fq^{-B}\zeta)$
in these coordinates. Let $X_\chi$ be a joint gauge and flavor character
of $N$. In the
convention of \cite[Section~2.3]{schrader2019ktheoretic}, put
$x_\chi=-X_\chi^{-1}$ and $a_\chi(\lambda)=
\langle\operatorname{wt}_G(x_\chi),\lambda\rangle$.
The minus sign records the change from $1-qX_\chi^{-1}$ to
$1+qx_\chi$. For a collection of subsets
$J=(J_i\subseteq\{1,\ldots,d_i\})$, write
$\lambda_J=\sum_i\sum_{r\in J_i}e_{i,r}$. The dressed minuscule
generators for fixed subset sizes and sign $\epsilon\in\{+1,-1\}$ are represented by
\begin{equation}\label{3:1152}
 \sum_J C_J^\epsilon(V)U^{\epsilon\lambda_J},\qquad
 C_J^\epsilon(w)=f_J(w)
 \frac{\prod_{a_\chi(\epsilon\lambda_J)>0}(1+qx_\chi(w))}
      {\prod_{\alpha:\langle\alpha,\epsilon\lambda_J\rangle<0}
                             (1-w^\alpha)}.
\end{equation}
The root product uses all roots with the displayed negative pairing.
The term $f_J$ is the transport of a dressing symmetric separately
in each chosen subset and its complement. In particular each subset
occurs once. This is the fixed-point formula
\cite[equations~(2.6)--(2.9)]{schrader2019ktheoretic}, with $w^\chi$
acting by $V^\chi$ and the bare shift acting by \eqref{3.902}.

For an arrow $i\to j$ with character $t_{ij}$, the weight
$X_\chi=t_{ij}w_{j,s}/w_{i,r}$ contributes $1-qt_{ij}^{-1}w_{i,r}/w_{j,s}$
to $C_J^+(w)$ when $r\in J_i$ and $s\notin J_j$, and to $C_J^-(w)$
when $r\notin J_i$ and $s\in J_j$.

The shifts in \eqref{3.902} and multiplication by rational functions of
$V$ realize $\mathcal D_{\mathrm{loc}}$ on functions that are meromorphic
in $\zeta$ and finitely supported in $B$. By \Cref{locthmk}, restriction
to $\KGroup{G}{\bN}$ gives a representation on the Weyl-invariant subspace.

Together with the Weyl-invariant multiplication operators, the
dressed generators generate the Coulomb branch by
\cite[Proposition~2.3]{schrader2019ktheoretic}. The two torus
normalizations in \eqref{eq:4.21} and \eqref{3:1152} are used only
with their respective presentations.

\subsection{A twisted trace for loop-free linear quivers}

The pure-gauge algebra $\mathcal A_0$ is the localization image of the
Coulomb branch algebra for the same group $G=\prod_i GL(V_i)$ with
matter representation $N=0$, over the same flavor coefficient ring.
For a positive root $\alpha$ and $k\in\mathbb Z$, put
$D_{\alpha,k}=\{w:\fp^k w^\alpha=1\}$, and write $s_\alpha$ and
$\alpha^\vee$ for the corresponding reflection and coroot. By
\cite[Definition~2.5 and Proposition~2.7]{schrader2019ktheoretic},
a Weyl-invariant localized operator $\sum_\lambda h_\lambda(V)U^\lambda$
belongs to $\mathcal A_0$ precisely when its coefficients have at most
simple poles along the $D_{\alpha,k}$, are regular elsewhere on the torus,
and satisfy, for every $\lambda,\alpha,k$,
\begin{equation}\label{eq:pure-gauge-residue}
 \operatorname{Res}_{D_{\alpha,k}}
 \bigl(h_\lambda+h_{s_\alpha\lambda+k\alpha^\vee}\bigr)=0.
\end{equation}

Let $\mathcal A$ be the localization image of $\KGroup{G}{\bN}$ and put
$K(w)=\prod_\chi E_\fq(x_\chi(w))$. In these coordinates the regularity
criterion of \Cref{teleman5} takes the form given in
\cite[Proposition~2.10]{schrader2019ktheoretic}:
\begin{equation}\label{eq:quiver-matter-image}
 \mathcal A=\mathcal A_0\cap K(V)^{-1}\mathcal A_0 K(V).
\end{equation}
Work first with generic unitary flavor parameters. In a
linear quiver the matter divisors are distinct from the root divisors,
and generic flavors distinguish repeated matter weights. In
particular, for an operator $\sum_\lambda h_\lambda(V)U^\lambda$
in this image, $h_\lambda$ has at most simple root poles and is
divisible, away from root divisors, by
\begin{equation}\label{eq:type-a-divisibility}
 \prod_\chi\prod_{0\le j<a_\chi(\lambda)}
               (1+\fq^{2j+1}x_\chi(w)).
\end{equation}
The contribution of a single weight to the conjugation multiplier is
\[
 \frac{E_\fq(x_\chi(w))}{E_\fq(x_\chi(\fp^\lambda w))}.
\]
For $a_\chi(\lambda)>0$ this ratio has the displayed denominator.
For $a_\chi(\lambda)<0$ it is a polynomial.

\begin{theorem}\label{thm:type-a-trace}
Put $r=\sum_i d_i$ and $\theta(z;\fp)=(z;\fp)_\infty(\fp/z;\fp)_\infty$.
With respect to normalized Haar measure $d^\times w$ on the compact
torus $T$, define the density $\mathcal D(w)$ by
\begin{equation}\label{3:1213}
 \mathcal D(w)=
 \prod_{\alpha>0}\theta(w^\alpha;\fp)\theta(w^{-\alpha};\fp)
 \prod_\chi E_\fq(x_\chi(w))E_\fq(x_\chi(w)^{-1}).
\end{equation}
The first product runs over the positive roots of $G$ and the second
over the matter characters of $N$. The localized image of $b$ has a unique finite expansion
$\sum_\lambda h_\lambda(b;V)U^\lambda$ by shift degree. Hence its zero-shift
coefficient $h_0(b;w)$ is independent of the expression for $b$ in the
generators. The functional defined by
\[
 \operatorname{Tr}_G(b)=\frac{(\fp;\fp)_\infty^{2r}}{|W|}
            \int_T h_0(b;w)\mathcal D(w)\,d^\times w
\]
satisfies $\operatorname{Tr}_G(ab)=\operatorname{Tr}_G(g(b)a)$ for all
$a,b$ in the Coulomb branch algebra. The twist $g$ multiplies the
coefficient of each shift $U^\lambda$ by the density ratio
\begin{align}
 G_\lambda(w)
 &=\frac{\mathcal D(\fp^\lambda w)}{\mathcal D(w)}\notag\\
 &=\prod_\chi \fq^{a_\chi(\lambda)^2}x_\chi(w)^{a_\chi(\lambda)}
   \prod_{\alpha>0}
   \fq^{-2\langle\alpha,\lambda\rangle^2}
   (w^\alpha)^{-2\langle\alpha,\lambda\rangle}.
 \label{eq:type-a-twist}
\end{align}
\end{theorem}

\begin{proof}
The product in \eqref{eq:type-a-twist} follows from
$\theta(\fp z;\fp)=-z^{-1}\theta(z;\fp)$ and the dilogarithm recursion.
In particular, each $G_\lambda$ is a Laurent monomial with invertible
scalar coefficient. The density ratio gives the cocycle identity
$G_{\lambda+\sigma}(w)=G_\lambda(w)G_\sigma(\fp^\lambda w)$, so the
twist respects multiplication in the localized difference algebra.

Fix a term of a dressed generator in \eqref{3:1152}, with
$\lambda=\epsilon\lambda_J$. Its dressing $f_J$ is a Laurent polynomial
invariant under $\operatorname{Stab}_W(\lambda)$, whose elements permute
the selected and unselected indices separately in each block. By Weyl
invariance of $\mathcal D$,
\[
 G_{s\lambda}(sw)
 =\frac{\mathcal D(s(\fp^\lambda w))}{\mathcal D(sw)}
 =G_\lambda(w) \qquad(s\in W).
\]
Thus $G_\lambda f_J$ is again a Laurent polynomial with the required
separate symmetries. The same identity shows that its transport to
$sJ$ is $G_{s\lambda}f_{sJ}$. Consequently the twist sends the entire
Weyl sum to the generator with this new dressing. It fixes the
Weyl-invariant multiplication operators since $G_0=1$. These operators
and the dressed generators generate the Coulomb branch by
\cite[Proposition~2.3]{schrader2019ktheoretic}. The reciprocal
multipliers $G_\lambda^{-1}$ are also Laurent units with the same Weyl
covariance, so the inverse twist preserves the generators in the same
way. The twist therefore restricts to an automorphism of the Coulomb
branch algebra.

The integral defining the functional exists because the vector
factor has a double zero along every root divisor and the
zero-shift coefficient has at most simple poles there. To prove
cyclicity, take terms $h_\lambda(V)U^\lambda$ of $a$ and
$h_{-\lambda}(V)U^{-\lambda}$ of $b$. Setting $y=\fp^\lambda w$ in
the integral for $ab$ gives the coefficient
$h_\lambda(\fp^{-\lambda}y)h_{-\lambda}(y)$.
Each root divisor can contribute at most a double pole from this
product, and the vector factor cancels it. For a matter character
with $a=a_\chi(\lambda)>0$, the crossed poles in the $x_\chi(y)$
coordinate are $-\fq^{2j+1}$ for $0\le j<a$. These are zeros of
the factors \eqref{eq:type-a-divisibility} in
$h_\lambda(\fp^{-\lambda}y)$. If $a<0$, the crossed poles are
$-\fq^{-2j-1}$ for $0\le j<-a$, and the factors in
$h_{-\lambda}(y)$ cancel them. For $a=0$ no pole is crossed.
All these cancellations are in the meromorphic integrand, so
they also apply where the divisors intersect. The homotopy of
tori now returns the contour to $T$ without encountering a pole.
By \eqref{eq:type-a-twist}, the integrand on the returned contour satisfies
\[
 h_\lambda(\fp^{-\lambda}y)h_{-\lambda}(y)\mathcal D(\fp^{-\lambda}y)
 =\bigl[G_{-\lambda}(y)h_{-\lambda}(y)\bigr]\,
   h_\lambda(\fp^{-\lambda}y)\mathcal D(y).
\]
The bracket is the degree $-\lambda$ coefficient of $g(b)$, and its
shift evaluates the coefficient of $a$ at $\fp^{-\lambda}y$. Thus the
right-hand side is the contribution of this pair to the integrand for
$g(b)a$. Summing over $\lambda$ gives
$\operatorname{Tr}_G(ab)=\operatorname{Tr}_G(g(b)a)$ as in \eqref{820}.
\end{proof}

When inverse flavor characters remain distinct from root data,
specialization to coincident unitary masses follows by continuity.
In fact the coefficients in \eqref{3:1152} depend polynomially on
flavor characters, while on the compact contour the matter
Pochhammer products converge uniformly and have no zero in the
denominator for $0<\fq<1$. After root-pole cancellation the
integrals of words in the generators therefore depend continuously
on those parameters. 

\subsection{The positive sesquilinear pairing}\label{sec:type-a-positive}

For a rational coefficient write $h^*(w)=\overline{h(1/\bar w)}$,
with coordinatewise inversion. In particular $x_\chi^*=x_\chi^{-1}$
for unitary flavors. The same operation applies to the meromorphic
products below. Use the factorization $\mathcal D=H^*H$ given by
\[
 H=H_{\rm rt}\prod_\chi E_\fq(x_\chi),\qquad
 H_{\rm rt}(w)=\prod_{\alpha>0} (w^\alpha)^{-1/2}\theta(w^\alpha;\fp).
\]
The root factor may be written on a cover of the torus. Its shift
ratios are single-valued, and the products in the integrals below
are independent of the square-root choices. Changing the system of
positive roots changes $H_{\rm rt}$ by a constant sign. Define
\begin{equation}\label{eq:type-a-rho}
 \rho(h_\lambda(V)U^\lambda)
 =h_\lambda^*(V)\frac{H(\fp^{-\lambda}V)}{H(V)}U^{-\lambda}.
\end{equation}

\begin{theorem}\label{thm:type-a-pairing}
Under the hypotheses of \Cref{thm:type-a-trace} at generic unitary
flavor parameters, $\rho$ is an antilinear algebra automorphism
of the localized ordinary Coulomb-branch image, and its square is
the cyclicity automorphism of that theorem. Write
\[
 \Phi_\lambda(b;\zeta)
 =H(\fq^{-\lambda}\zeta)\,h_\lambda(b;\fq^{-\lambda}\zeta).
\]
The following positive-definite pairing identity holds:
\begin{equation}\label{eq:type-a-pairing}
 \operatorname{Tr}_G(\rho(a)b)=
 \frac{(\fp;\fp)_\infty^{2r}}{|W|}
 \sum_\lambda\int_T
 \overline{\Phi_\lambda(a;\zeta)}\,\Phi_\lambda(b;\zeta)
 \,d^\times\zeta .
\end{equation}
\end{theorem}

\begin{proof}
On the ambient meromorphic difference algebra the map is
$\operatorname{Ad}_{H(V)^{-1}}\circ\iota$, where
\[
 \iota(h(V)U^\lambda)=h^*(V)U^{-\lambda}.
\]
Inversion of the torus
interchanges the two shift signs, so $\iota$ is multiplicative.
Applying \eqref{eq:type-a-rho} twice gives the multiplier
$\mathcal D(\fp^\lambda w)/\mathcal D(w)$.

To prove that $\rho$ preserves $\mathcal A$, we use
\eqref{eq:quiver-matter-image}. The map $\iota$ preserves
$\mathcal A_0$ by \eqref{eq:pure-gauge-residue}, since it sends
$D_{\alpha,k}$ to $D_{\alpha,-k}$ and negates both paired shifts.
Conjugation by $H_{\rm rt}(V)^{-1}$ preserves $\mathcal A_0$ as
well. Its factor for a root $z=w^\alpha$ and a shift with
$d=\langle\alpha,\lambda\rangle$ is
$(-1)^d \fq^{-d^2}z^{-d}$. In the paired shifts on $z=\fp^{-k}$,
$d$ is replaced by $2k-d$, leaving the value of this factor
unchanged. To compare the other factors one may order the
positive roots so that $\alpha$ is simple. The transposition
then permutes the other positive roots, and the shifted torus
points are related by this transposition on the divisor.
Thus the paired residues remain opposite. The ratios are
Laurent units, so the simple-pole condition also survives.

For any $b\in\mathcal A$, the operator $\iota(K(V)bK(V)^{-1})$
belongs to $\mathcal A_0$. Conjugate it first by
$H_{\rm rt}(V)^{-1}$. Next put $Q=K^*K$.
Conjugation by $Q(V)^{\pm1}$ preserves $\mathcal A_0$. Its Laurent
multipliers agree on pairs of reflected shifts because $Q$ is
Weyl-invariant and regular and nonzero at a generic point of
each root divisor. The resulting operator after conjugation
by $Q(V)^{-1}$ is $\rho(b)$, using $\iota(K(V))=K^*(V)$.
Moreover $K(V)\rho(b)K(V)^{-1}=H_{\rm rt}(V)^{-1}\iota(b)H_{\rm rt}(V)$
is in $\mathcal A_0$. This proves $\rho(b)\in\mathcal A$.
The square is an automorphism by \Cref{thm:type-a-trace},
so $\rho$ is bijective.

The contribution of degree $\lambda$ to
$\operatorname{Tr}_G(\rho(a)b)$ is the integral with coefficient
\[
 H^*(w)h_\lambda(a;w)^*\,
 H(\fp^{-\lambda}w)h_\lambda(b;\fp^{-\lambda}w).
\]
Move the contour from $T$ to $\fq^\lambda T$. Both root factors
have a simple zero at each affine root divisor. These zeros
cancel the possible simple poles in the two operator coefficients,
also when root divisors intersect. For a matter weight with
$a_\chi(\lambda)>0$, divisibility \eqref{eq:type-a-divisibility}
and the dilogarithm recurrence make
$E_\fq(x_\chi)h_\lambda$ regular at the crossed matter divisors.
Indeed multiplication by the displayed matter factors replaces
$E_\fq(x_\chi)$ by $E_\fq(\fp^{a_\chi(\lambda)}x_\chi)$.
For the starred factor the same cancellation applies to
$x_\chi^{-1}$. With $a_\chi(\lambda)\le0$, the arguments of
the two matter products stay at modulus at most one throughout
the deformation. Hence there are no remaining poles on the
homotopy. Substituting $w=\fq^\lambda\zeta$ gives the integrand
in \eqref{eq:type-a-pairing}. A nonzero rational coefficient
cannot vanish on a full-dimensional real torus after the
removable singularities are filled in. The product $H$ is
nonzero on an open subset there. Thus the pairing is definite.
\end{proof}

\subsection{Cyclicity of the quiver spherical vector}

Assume $0<\fq<1$ and the generic unitary flavor parameters of
\Cref{thm:type-a-pairing}.

\begin{definition}[Quiver Hilbert space and spherical vector]\label{def:quiver-vacuum-space}
For $B\in\Lambda$ put
$d\nu_B(\zeta)=|H(\fq^{-B}\zeta)|^2\,d^\times\zeta$.
Let $\mathcal H_G$ be the space of square-integrable functions on
$\Lambda\times T$ satisfying $F(sB,s\zeta)=F(B,\zeta)$ almost everywhere,
with norm
\[
 \|F\|_{\mathcal H_G}^2
 =\frac{(\fp;\fp)_\infty^{2r}}{|W|}
   \sum_{B\in\Lambda}\int_T |F(B,\zeta)|^2\,d\nu_B(\zeta).
\]
The spherical vector is $\Omega(B,\zeta)=\delta_{B,0}$.
\end{definition}

The density of $\nu_B$ is defined Haar-almost everywhere and is independent
of the square-root choices in $H_{\rm rt}$. The Weyl group permutes the
matter factors and changes $H_{\rm rt}$ by a sign, so
$d\nu_{sB}(s\zeta)=d\nu_B(\zeta)$ for $s\in W$.
For $b\in\mathcal A$, the difference action gives
\[
 (b\Omega)(B,\zeta)=h_B(b;\fq^{-B}\zeta),\qquad
 \Phi_B(b;\zeta)=H(\fq^{-B}\zeta)(b\Omega)(B,\zeta).
\]
Indeed, only the shift $U^B$ reaches the $B$-sector from $0$. Thus
\eqref{eq:type-a-pairing} identifies $\langle a\Omega,b\Omega\rangle_{\mathcal H_G}$
with $\operatorname{Tr}_G(\rho(a)b)$.

\begin{lemma}\label{lem:quiver-orbit-support}
Fix $\lambda\in\Lambda$, let $W_\lambda=\operatorname{Stab}_W(\lambda)$,
and let $L_\lambda$ be the Laurent polynomial in \eqref{eq:type-a-divisibility}.
For each $W_\lambda$-invariant Laurent polynomial $f$, the operator
\[
 b_{\lambda,f}=\sum_{s\in W/W_\lambda}
       \bigl(s(L_\lambda f)\bigr)(V)U^{s\lambda},
 \qquad (sh)(w)=h(s^{-1}w),
\]
belongs to $\mathcal A$. Its action on $\Omega$ is supported on $W\lambda$
and has value $(L_\lambda f)(\fq^{-\lambda}\zeta)$ at $B=\lambda$.
\end{lemma}
\begin{proof}
The weights are permuted by $W$, so $sL_\lambda=L_{s\lambda}$.
Thus the sum is independent of coset representatives and is Weyl
invariant. Its coefficients are Laurent polynomials, whose residues in
\eqref{eq:pure-gauge-residue} all vanish. Hence $b_{\lambda,f}\in\mathcal A_0$.
Conjugation by $K(V)$ multiplies its degree-$\lambda$ coefficient by
$K(w)/K(\fp^\lambda w)$. For $a_\chi(\lambda)>0$ the denominator of the
$\chi$-factor is canceled by the corresponding factors of $L_\lambda$.
For $a_\chi(\lambda)\le0$ the ratio for $\chi$ is already a polynomial
in $x_\chi(w)$. By Weyl covariance the conjugated coefficients are
Laurent polynomials throughout the orbit, so the conjugate also belongs
to $\mathcal A_0$. Now \eqref{eq:quiver-matter-image} gives
$b_{\lambda,f}\in\mathcal A$. The assertion about $b_{\lambda,f}\Omega$
follows by reading off its shift coefficients.
\end{proof}

\begin{theorem}[The quiver vacuum bimodule and its density]\label{thm:quiver-vacuum-cyclic}
For the pure gauge theory and the framed linear quivers above, let
$\Omega$ be the spherical vector of Definition~\ref{def:quiver-vacuum-space}.
The vacuum map $b\mapsto b\Omega$ identifies the regular $\mathcal A$-bimodule
with the algebraic orbit $\mathcal A\Omega\subset\mathcal H_G$.
The left action is $L_a(b\Omega)=(ab)\Omega$. For
$a=\sum_\lambda h_\lambda(a;V)U^\lambda$, the commuting right action is
\begin{equation}\label{eq:quiver-right-action}
 (R_a F)(B,\zeta)=\sum_\lambda
 h_\lambda(a;\fq^{B-2\lambda}\zeta)\,
 F(B-\lambda,\fq^{-\lambda}\zeta),\qquad F\in\mathcal A\Omega .
\end{equation}
Here each sector of $F=b\Omega$ is evaluated using its meromorphic
coefficient representative, and the sum is taken before restriction to $T$.
The orbit is dense in $\mathcal H_G$, and the vacuum map extends to a
unitary map from the completion of $\mathcal A$ for \eqref{eq:type-a-pairing}
onto $\mathcal H_G$.
\end{theorem}
\begin{proof}
The vacuum map is isometric by \eqref{eq:type-a-pairing} and injective by
\Cref{thm:type-a-pairing}. To compute right multiplication, take the
degree-$B$ coefficient of $ba$ in the difference algebra:
\[
 h_B(ba;w)=\sum_\lambda h_{B-\lambda}(b;w)\,
                   h_\lambda(a;\fp^{B-\lambda}w).
\]
At $w=\fq^{-B}\zeta$, the first factor is
$F(B-\lambda,\fq^{-\lambda}\zeta)$ and $\fp^{B-\lambda}w=\fq^{B-2\lambda}\zeta$.
This proves $R_a(b\Omega)=(ba)\Omega$. In particular both actions preserve
the orbit, and $L_a\Omega=R_a\Omega=a\Omega$. Associativity gives
$R_aR_c=R_{ca}$ and $L_cR_a=R_aL_c$, proving the bimodule assertion.
It remains to prove density.

A Weyl-invariant function supported on $W\lambda$ is determined by its
restriction to $B=\lambda$, which lies in $L^2(T,d\nu_\lambda)^{W_\lambda}$.
Conversely each such restriction extends by Weyl symmetry, and its
squared norm in $\mathcal H_G$ is its sector norm squared times
$(\fp;\fp)_\infty^{2r}|W\lambda|/|W|$.

Put $\ell_\lambda(\zeta)=L_\lambda(\fq^{-\lambda}\zeta)$ and
$a_\chi=a_\chi(\lambda)$. As a meromorphic identity on the torus cover,
\[
 H(\fq^{-\lambda}\zeta)\ell_\lambda(\zeta)
 =H_{\rm rt}(\fq^{-\lambda}\zeta)
     \prod_\chi E_\fq\bigl(\fq^{|a_\chi|}x_\chi(\zeta)\bigr).
\]
Indeed $x_\chi(\fq^{-\lambda}\zeta)=\fq^{-a_\chi}x_\chi(\zeta)$.
For $a_\chi>0$ the factors of $\ell_\lambda$ apply
$E_\fq(\fq^2z)=(1+\fq z)E_\fq(z)$ exactly $a_\chi$ times. For $a_\chi\le0$
the argument is already $\fq^{|a_\chi|}x_\chi(\zeta)$.
On $T$ the matter factors on the right are bounded and nonzero.
The root factor has bounded modulus and its zeros lie on finitely many
root subtori for this fixed $\lambda$, hence have Haar measure zero.
It follows that $d\mu_\lambda=|\ell_\lambda|^2\,d\nu_\lambda$ is a finite
$W_\lambda$-invariant measure. Each factor in $\ell_\lambda$ has a nonconstant character since it
comes from a weight with $a_\chi>0$. Thus $\ell_\lambda$ is a nonzero
Laurent polynomial and its zero set is Haar-null, hence also $\nu_\lambda$-null.

Laurent polynomials are uniformly dense in $C(T)$ and hence dense in
$L^2(T,d\mu_\lambda)$. Averaging over $W_\lambda$ gives density in
the invariant subspace. As $\fq^{-\lambda}$ is fixed by $W_\lambda$,
the functions $\zeta\mapsto f(\fq^{-\lambda}\zeta)$ range over all
invariant Laurent polynomials. Multiplication by $\ell_\lambda$ maps
$L^2(T,d\mu_\lambda)^{W_\lambda}$ isometrically onto
$L^2(T,d\nu_\lambda)^{W_\lambda}$, with inverse given by division
almost everywhere. By \Cref{lem:quiver-orbit-support} the resulting
dense family is realized by orbit vectors supported on $W\lambda$.
Truncation to finitely many Weyl orbits converges in the Hilbert norm,
which proves the assertion.
\end{proof}



\section{Example: central quotients of \texorpdfstring{$U_\fq(\mathfrak{sl}_2)$}{Uq(sl2)} and their twisted traces}\label{sec:examples}

For a one-dimensional gauge torus with $f$ matter weights $+1$,
fix $0<\fq<1$, $\fp=\fq^2$, and unitary flavor parameters $\mu_1,\ldots,\mu_f$.
Put $D(v)=\prod_{j=1}^f(1+\fq^{-1}\mu_j v)$. By \eqref{eq:4.21},
the algebra generators $v^{\pm1},u_+,u_-$ act by $V^{\pm1}$,
$M_1=U$, and $M_{-1}=D(V)U^{-1}$. Since $U D(V)U^{-1}=D(\fp V)$,
their relations are
\[
 u_\pm v=\fp^{\pm1}vu_\pm,\qquad
 u_+u_-=D(\fp v),\qquad u_-u_+=D(v).
\]
For $f=1$ and $\mu_1=1$ these give the basic $\fq$-Weyl example.

The trace of $u_+u_-$ is the integral of $D(\fp v)$ against the vacuum
density in \eqref{def996}. On the centered contour $v=\fq^{-1}\zeta$,
each $x=\mu_j\zeta$ contributes
\[
 (1+x)E_\fq(\fq^{-1}x)E_\fq(\fq x^{-1})
 =E_\fq(\fq x)E_\fq(\fq x^{-1})=|(-\fp x;\fp)_\infty|^{-2}.
\]
Thus \eqref{eq:centered-flavored} gives both orders explicitly:
\[
 \begin{aligned}
 \operatorname{Tr}_0(u_+u_-)&=(\fp;\fp)_\infty^2
       \int_{S^1}\prod_{j=1}^f|(-\fp\mu_j\zeta;\fp)_\infty|^{-2}\,d^\times\zeta,\\
 \operatorname{Tr}_0(u_-u_+)&=(\fp;\fp)_\infty^2
       \int_{S^1}\prod_{j=1}^f
       \frac{\mu_j\zeta}{|(-\fp\mu_j\zeta;\fp)_\infty|^2}\,d^\times\zeta .
 \end{aligned}
\]
In the second line $a_j(-1)=-1$ contributes one factor $\mu_j\zeta$
per flavor.

We now specialize to two flavors with $(\mu_1,\mu_2)=(\mu,\mu^{-1})$
and identify the resulting algebra with a central quotient of $U_\fq(\mathfrak{sl}_2)$.
Write $s=\mu+\mu^{-1}$
and $d=\fq-\fq^{-1}$. Consider the following images in the specialized Coulomb branch algebra
$\KGroup{\CC^*}{\CC^2}$:
\[
 \phi(K)=v,\qquad \phi(E)=-\frac{\fq}{d}v^{-1}u_-,\qquad
 \phi(F)=\frac{u_+}{d}.
\]
The commutation relations with $v$ give $\phi(K)\phi(E)\phi(K)^{-1}=\fq^2\phi(E)$
and $\phi(K)\phi(F)\phi(K)^{-1}=\fq^{-2}\phi(F)$. Using $u_+v^{-1}=\fq^{-2}v^{-1}u_+$
in the second product gives
\[
 \begin{aligned}
 d^2\phi(E)\phi(F)&=-\fq v^{-1}D(v)=-\fq v^{-1}-s-\fq^{-1}v,\\
 d^2\phi(F)\phi(E)&=-\fq^{-1}v^{-1}D(\fp v)=-\fq^{-1}v^{-1}-s-\fq v .
 \end{aligned}
\]
Subtracting yields $[\phi(E),\phi(F)]=(v-v^{-1})/d$. Thus $\phi$ extends
to an algebra homomorphism
$U_\fq(\mathfrak{sl}_2)\to\KGroup{\CC^*}{\CC^2}$ in the convention of
\cite[Section~3.4]{gaiotto2024schur}. The second product gives the
value $-s$ for the Casimir $C=d^2FE+\fq K+\fq^{-1}K^{-1}$.

In fact this map induces an isomorphism
\[
 U_\fq(\mathfrak{sl}_2)/\langle C+\mu+\mu^{-1}\rangle
       \ \xrightarrow{\ \sim\ }\ \KGroup{\CC^*}{\CC^2} .
\]
It is surjective since $v^{\pm1}=\phi(K^{\pm1})$, $u_+=d\phi(F)$,
and $u_-=-d\phi(KE)/\fq$. For injectivity, the Casimir relation and the
commutator express both $FE$ and $EF$ as Laurent polynomials in $K$.
Moving $K^{\pm1}$ to the left and reducing adjacent unlike letters
therefore writes every class as a finite sum
\[
 r_0(K)+\sum_{n\ge1}\bigl(r_n(K)F^n+t_n(K)E^n\bigr)
\]
with Laurent-polynomial coefficients. In the difference model,
$F^n$ and $E^n$ have shifts $U^n$ and $U^{-n}$, respectively,
each with a nonzero Laurent-polynomial coefficient. Independence of
distinct shifts in \Cref{s6} and the absence of zero divisors in
$\mathbb C[V^{\pm1}]$ force all coefficients of a class in the
kernel to vanish.

Composing this quotient map with the difference-operator action gives
the left action $\pi$ in the Schur spherical principal series
\cite[Sections~3.3--3.4]{gaiotto2024schur}, namely
\[
 \pi(K)=V,\qquad \pi(E)=-\frac{\fq}{d}V^{-1}M_{-1},\qquad
 \pi(F)=\frac{M_1}{d}.
\]

\begin{corollary}[Cyclicity in the two-flavor principal series]\label{cor:sqed2}
Let $0<\fq<1$, $\fp=\fq^2$ and $|\mu|=1$. In
$\mathcal H=L^2(\mathbb Z\times S^1)$ with counting measure in
$B$ and normalized Haar measure in $\zeta$, the spherical vector
\[
 \Omega(B,\zeta)=\delta_{B,0}(\fp;\fp)_\infty E_\fq(\mu\zeta)E_\fq(\mu^{-1}\zeta)
\]
satisfies $\overline{\pi(U_\fq(\mathfrak{sl}_2))\Omega}^{\,\mathcal H}=\mathcal H$.
\end{corollary}

\begin{proof}
Both matter weights are $+1$, so \eqref{eq:3.4.20} gives
$M_{\pm n}=M_{\pm1}^{\,n}$ for $n\ge1$. Since $M_1=d\,\pi(F)$ and
$M_{-1}=-(d/\fq)\pi(KE)$, for each $k\in\mathbb Z$ we have
\[
 \begin{aligned}
 V^kM_n\Omega    &= d^n\,\pi(K^kF^n)\Omega,\\
 V^kM_{-n}\Omega &= (-d/\fq)^n\,\pi\bigl(K^k(KE)^n\bigr)\Omega .
 \end{aligned}
\]
In the zero sector the corresponding vectors are $V^k\Omega=\pi(K^k)\Omega$.
Thus the $U_\fq(\mathfrak{sl}_2)$-orbit contains the sector vectors whose
span is dense in $\mathcal H$ by \Cref{thm:torus-vacuum-cyclic} with
flavor parameters $\mu,\mu^{-1}$.
\end{proof}

\section*{Acknowledgments}
I thank Constantin Teleman and Davide Gaiotto for their insights.
Part of this work is also included in my doctoral thesis at the
University of Waterloo.

This work was supported in part by Perimeter Institute for Theoretical
Physics, a Mitacs Globalink Research Award, and the DFG Cluster of
Excellence Quantum Universe.

\bibliographystyle{plainnat}
\bibliofont
\bibliography{refs}

@article{Braverman:2016wma,
  author = {Braverman, Alexander and Finkelberg, Michael and Nakajima, Hiraku},
  title = {Towards a mathematical definition of {Coulomb} branches of $3$-dimensional $\mathcal{N}=4$ gauge theories, {II}},
  journal = {Adv. Theor. Math. Phys.},
  year = {2018},
  volume = {22},
  number = {5},
  pages = {1071--1147},
  doi = {10.4310/ATMP.2018.v22.n5.a1},
  eprint = {1601.03586},
  archivePrefix = {arXiv},
  primaryClass = {math.RT}
}

@inproceedings{Seiberg:1996nz,
    author = "Seiberg, Nathan and Witten, Edward",
    title = "{Gauge dynamics and compactification to three-dimensions}",
    booktitle = "{Conference on the Mathematical Beauty of Physics (In Memory of C. Itzykson)}",
    eprint = "hep-th/9607163",
    archivePrefix = "arXiv",
    reportNumber = "IASSNS-HEP-96-78, RU-96-55",
    pages = "333--366",
    month = "6",
    year = "1996"
}

@article{Gaiotto:2010be,
    author = "Gaiotto, Davide and Moore, Gregory W. and Neitzke, Andrew",
    title = "{Framed BPS States}",
    eprint = "1006.0146",
    archivePrefix = "arXiv",
    primaryClass = "hep-th",
    journal = "Adv. Theor. Math. Phys.",
    volume = "17",
    number = "2",
    pages = "241--397",
    year = "2013"
}

@misc{schrader2019ktheoretic,
  author = {Schrader, Gus and Shapiro, Alexander},
  title = {{$K$}-theoretic {Coulomb} branches of quiver gauge theories and cluster varieties},
  year = {2026},
  howpublished = {\href{https://arxiv.org/abs/1910.03186v2}{arXiv:1910.03186v2}},
  eprint = {1910.03186v2},
  archivePrefix = {arXiv},
  primaryClass = {math.QA}
}

@article{teleman2019role,
  author = {Teleman, Constantin},
  title = {The r\^ole of {Coulomb} branches in {2D} gauge theory},
  journal = {J. Eur. Math. Soc.},
  year = {2021},
  volume = {23},
  number = {11},
  pages = {3497--3520},
  doi = {10.4171/JEMS/1071},
  eprint = {1801.10124},
  archivePrefix = {arXiv},
  primaryClass = {math.AG}
}

@inproceedings{klyuev2024,
  author = {Klyuev, Daniil},
  title = {A different approach to positive traces on generalized {$q$-Weyl} algebras},
  booktitle = {{Lie Theory and Its Applications in Physics}},
  publisher = {Springer},
  year = {2025},
  pages = {493--498},
  doi = {10.1007/978-981-97-6453-2_41},
  note = {Preprint: \href{https://arxiv.org/abs/2406.13120}{arXiv:2406.13120}},
  eprint = {2406.13120},
  archivePrefix = {arXiv},
  primaryClass = {math.RT}
}

@misc{gaiotto2024schur,
  author = {Gaiotto, Davide and Teschner, J{\"o}rg},
  title = {{Schur} quantization and complex {Chern--Simons} theory},
  year = {2024},
  howpublished = {\href{https://arxiv.org/abs/2406.09171}{arXiv:2406.09171}},
  eprint = {2406.09171},
  archivePrefix = {arXiv},
  primaryClass = {hep-th}
}

@misc{gaiotto2026kqalgebras,
  author = {Davide Gaiotto},
  title = {{$K_{\mathfrak q}$}-algebras},
  howpublished = {\href{https://arxiv.org/abs/2609.38702}{arXiv:2609.38702}},
  year = {2026},
  eprint = {2609.38702},
  archivePrefix = {arXiv},
  primaryClass = {math.QA}
}

@misc{zhang2025analytical,
  author = {Zhang, Keke},
  title = {Analytical traces on {Coulomb} branches of quiver gauge theories},
  year = {2025},
  howpublished = {\href{https://arxiv.org/abs/2510.20045}{arXiv:2510.20045}},
  eprint = {2510.20045},
  archivePrefix = {arXiv},
  primaryClass = {math.RT}
}
\end{document}